\documentclass[11pt]{article}

\usepackage[letterpaper,margin=1.25in]{geometry}
\usepackage{amsmath,amssymb,amsfonts,amsthm}
\usepackage{mathtools}
\usepackage{mathrsfs}
\usepackage{appendix}
\usepackage{cite}
\usepackage{xcolor}
\usepackage[
colorlinks=true,
linkcolor=blue,
citecolor=blue,
urlcolor=blue
]{hyperref}

\numberwithin{equation}{section}
\allowdisplaybreaks

\theoremstyle{plain}
\newtheorem{theorem}{Theorem}[section]
\newtheorem{lemma}[theorem]{Lemma}

\newtheorem{proposition}[theorem]{Proposition}

\theoremstyle{remark}
\newtheorem{remark}[theorem]{Remark}

\title{Pointwise decay and Liouville-type theorems for the stationary Navier--Stokes equations in $\mathbb R^3$}

\author{Juhyeong Lee and Zhibing Zhang}

\date{}

\begin{document}

\maketitle

\begin{abstract}
We establish Liouville-type theorems for smooth stationary Navier--Stokes solutions in $\mathbb R^3$ under pointwise decay conditions. We derive decay criteria on the velocity and the head-pressure gradient with exponents $2/3$ and $9/4$, respectively, allowing additional logarithmic growth factors. We also establish a Liouville-type criterion under the vorticity decay condition $|\omega(x)|=o(|x|^{-8/5})$. The velocity criterion requires no additional assumptions, while for the other two criteria, the usual uniform velocity decay condition is replaced by the substantially weaker growth condition $\int_{B_R}|u|^2\,dx=o(R^5)$. Our approach employs a smooth nonlinear truncation of the head pressure to derive parameter-dependent exterior flux estimates. Optimizing the truncation parameter and combining the resulting estimates with localized Biot--Savart estimates and a discrete summation argument, we establish the stated Liouville criteria without assuming finite Dirichlet energy.


\end{abstract}

\section{Introduction}

We consider the stationary incompressible Navier--Stokes equations in $\mathbb R^3$:
\begin{equation}\label{eq:1.1}
\begin{cases}
-\Delta u+(u\cdot\nabla)u+\nabla p=0,\\
\nabla\cdot u=0.
\end{cases}
\end{equation}
Here $u:\mathbb R^3\to\mathbb R^3$ denotes the velocity field and $p:\mathbb R^3\to\mathbb R$ the pressure. We denote the head pressure and the vorticity by
\[
Q:=\frac12|u|^2+p,
\qquad
\omega:=\nabla\times u,
\]
respectively. Throughout this paper, for $R>0$, we write
\[
B_R:=\{x\in\mathbb R^3:|x|<R\},
\qquad
A_R:=B_{2R}\setminus B_R.
\]
The letter $C$ denotes a generic positive constant that may vary from line to line.

A classical Liouville-type problem asks whether every smooth solution of \eqref{eq:1.1} satisfying the uniform decay condition
\begin{equation}\label{eq:1.2}
u(x)\to0\qquad\text{as }|x|\to+\infty
\end{equation}
and the finite Dirichlet energy condition
\begin{equation}\label{eq:1.3}
\int_{\mathbb R^3}|\nabla u|^2\,dx<+\infty
\end{equation}
must satisfy $u\equiv0$. This problem was discussed by Galdi \cite[Remark X.9.4]{12} and was also formulated as a conjecture by Tsai \cite[Conjecture 2.5]{22}. Although the problem remains open in general, several Liouville-type results have been established under additional assumptions. Galdi \cite[Theorem X.9.5]{12} proved that $u\equiv0$ if $u\in L^{9/2}(\mathbb R^3)$. Chae \cite{4} obtained the same conclusion under \eqref{eq:1.2} and the additional assumption $\Delta u\in L^{6/5}(\mathbb R^3)$. Chae--Wolf \cite{6} gave a logarithmic improvement of Galdi's $L^{9/2}$ criterion. Jarr\'in \cite{13} extended the classical $L^{9/2}$ criterion to the Lorentz spaces $L^{9/2,q}(\mathbb R^3)$ with $9/2<q<\infty$. Related weighted integrability criteria were obtained by Fierro--Vergara-Hermosilla \cite{11}. In another direction, Seregin \cite{21} established triviality under the assumption $u\in L^6(\mathbb R^3)\cap BMO^{-1}(\mathbb R^3)$.

The head pressure has played an important role in the study of Liouville-type theorems for \eqref{eq:1.1}. For solutions satisfying \eqref{eq:1.2} and \eqref{eq:1.3}, the pressure converges to a constant at infinity; see
\cite[Theorem X.5.1, p.~688]{12}. Subtracting this constant from $p$, we may assume that $p(x),\,Q(x)\to0$ as $|x|\to+\infty$. In this setting, Chae \cite{7} established a Liouville theorem under either of the relative decay conditions
\[
\sup_{x\in\mathbb{R}^3}\frac{|u(x)|^2}{|Q(x)|}<+\infty
\quad\text{or}\quad
\sup_{x\in\mathbb{R}^3}\frac{|p(x)|}{|Q(x)|}<+\infty.
\]
This result was subsequently improved by Bang--Yang \cite{1} through logarithmic refinements, while Chae \cite{8} obtained a further generalization based on the Osgood criterion.

From a different perspective, Chae \cite{9} established Liouville-type criteria under pointwise decay conditions involving lower bounds for the head pressure. Under \eqref{eq:1.3}, with $Q$ normalized to vanish at infinity, the velocity is constant if, for some $\alpha,\beta>0$ and all sufficiently large $|x|$, either of the following conditions holds:
\[
|Q(x)|\ge C\|Q\|_{L^\infty}|x|^{-\alpha},
\qquad
|u(x)|=O(|x|^{-\beta}),
\qquad \beta\ge\frac{\alpha}{2},
\]
or
\begin{equation}\label{eq:1.4}
|Q(x)|\ge C\|Q\|_{L^\infty}|x|^{-\alpha},
\qquad
|\nabla Q(x)|=O(|x|^{-\beta}),
\qquad \beta\ge2\alpha.
\end{equation}
Liu--Tan \cite{20} further refined these criteria by incorporating logarithmic corrections.

Other Liouville-type criteria have been obtained through pointwise decay estimates for the head-pressure gradient and the vorticity. In a recent preprint, under the finite Dirichlet energy condition \eqref{eq:1.3},
Kozono--Terasawa--Wakasugi \cite{18} proved that
\begin{equation}\label{eq:1.5}
|\nabla Q(x)|=O(|x|^{-5/2})
\end{equation}
implies constancy of the velocity without imposing any pointwise lower bound on the head pressure. They also extended the range of admissible decay exponents in \eqref{eq:1.4}, showing that the conclusion remains valid when
\begin{equation}\label{eq:1.6}
|Q(x)|\ge C\|Q\|_{L^\infty}|x|^{-\alpha},
\qquad
|\nabla Q(x)|=O(|x|^{-\beta}),
\qquad
\beta>\frac{\alpha+3}{2}.
\end{equation}
Concerning the vorticity, for solutions satisfying \eqref{eq:1.2}, Kozono--Terasawa--Wakasugi \cite{15} established a Liouville theorem under the pointwise decay condition
\[
|\omega(x)|=o(|x|^{-5/3}).
\]
In another recent preprint, Wu \cite[Proposition 6.1]{24} extended this result using weak-Lorentz space estimates, allowing the slower decay
\begin{equation}\label{eq:1.7}
|\omega(x)|=O(|x|^{-\gamma}),
\qquad \gamma>\frac{3}{s_*},
\end{equation}
where $s_*=1.8709635\ldots$ is the unique root of $s^3-2s^2-19s+36=0$ in $(9/5,2)$. For related decay estimates and Liouville-type results in axisymmetric settings and cylindrical or periodic geometries, we refer to \cite{2,3,5,10,14,16,17,19,23}.

Motivated by these results, we establish Liouville-type criteria under pointwise decay conditions on the velocity, the gradient of the head pressure, and the vorticity, without imposing \eqref{eq:1.2} or \eqref{eq:1.3} as additional assumptions. Our approach is based on a smooth nonlinear truncation of the head pressure. More precisely, we introduce
\[
b_\tau(t):=t-\tau\arctan\frac{t}{\tau},
\qquad t\in\mathbb R,\quad \tau>0,
\]
and exploit the decomposition
\[
t=\bigl(t-b_\tau(t)\bigr)+b_\tau(t).
\]
Applying this decomposition to the head pressure relative to its annular average and using two spatial cutoff functions, we derive an exterior flux estimate without requiring a normalization of the head pressure at infinity.
Optimizing the two competing error terms of orders $\tau$ and $\tau^{-1}$ gives a bound for the vorticity inside a ball in terms of the velocity and the gradient of the head pressure in the exterior region.

A complementary exterior estimate controls the gradient of the head pressure in terms of the velocity and the vorticity. Localized Biot--Savart estimates further allow us to recover velocity estimates from the growth of the
vorticity. These estimates, together with a discrete summation argument, enable us to rule out nonzero vorticity under the prescribed decay conditions.

Our first result establishes a Liouville-type criterion under a pointwise decay condition on the velocity, allowing additional logarithmic growth factors without imposing further assumptions on the solution.

\begin{theorem}\label{thm:1.1}
Let $(u,p)$ be a smooth solution of \eqref{eq:1.1}.
Let $g\in C^1([1,+\infty))$ be a positive function satisfying
\begin{equation}\label{eq:1.8}
\lim_{r\to+\infty}\frac{rg'(r)}{g(r)}=0,
\qquad
\int_1^\infty\frac{dr}{rg(r)}=+\infty.
\end{equation}
Suppose that
\begin{equation}\label{eq:1.9}
|u(x)|=O\left(|x|^{-2/3}g(|x|)^{1/3}\right)
\qquad\text{as }|x|\to+\infty.
\end{equation}
Then $u\equiv0$ and $p$ is constant.
\end{theorem}

Our next result establishes analogous Liouville-type criteria for the gradient of the head pressure and the vorticity under a mild growth condition on the velocity.

\begin{theorem}\label{thm:1.2}
Let $(u,p)$ be a smooth solution of \eqref{eq:1.1} satisfying
\begin{equation}\label{eq:1.10}
\lim_{R\to+\infty}\frac{1}{R^5}
\int_{B_R}|u|^2\,dx=0.
\end{equation}
Let $g\in C^1([1,+\infty))$ be a positive function
satisfying \eqref{eq:1.8}.
Suppose that either of the following conditions holds:
\begin{equation}\label{eq:1.11}
|\nabla Q(x)|=O\left(|x|^{-9/4}g(|x|)^{1/4}\right)
\qquad\text{as }|x|\to+\infty,
\end{equation}
\begin{equation}\label{eq:1.12}
|\omega(x)|=o(|x|^{-8/5})
\qquad\text{as }|x|\to+\infty.
\end{equation}
Then $u$ is a constant vector and $p$ is constant.
\end{theorem}

\begin{remark}\label{rmk:1.3}
The growth condition \eqref{eq:1.10} in Theorem~\ref{thm:1.2} is substantially weaker than the uniform decay condition \eqref{eq:1.2} and is sharp with respect to the order of growth of $\int_{B_R}|u|^2\,dx$. Indeed, for any nonzero symmetric traceless matrix $A\in\mathbb R^{3\times3}$, the pair
\[
u(x)=Ax,
\qquad
p(x)=-\frac12|Ax|^2
\]
defines a smooth nonconstant solution of \eqref{eq:1.1}. For this solution, we have $\omega\equiv0$, $Q\equiv0$, and
\[
\int_{B_R}|u|^2\,dx=c_AR^5
\qquad\text{for some }c_A>0.
\]
Hence, even when both \eqref{eq:1.11} and \eqref{eq:1.12} hold, the growth condition \eqref{eq:1.10} cannot be relaxed to $\int_{B_R}|u|^2\,dx=O(R^5)$.
\end{remark}

\begin{remark}\label{rmk:1.4}
The assumptions on $g$ in \eqref{eq:1.8} are satisfied, for instance, by
\[
g(r)=\log(e+r)
\quad\text{or}\quad
g(r)=\log(e+r)\log\log(e^e+r).
\]
Thus, the decay conditions \eqref{eq:1.9} and \eqref{eq:1.11} admit additional logarithmic growth factors of this type. Taking $g\equiv1$ and noting \eqref{eq:1.12}, we see that the corresponding conclusions of Theorems~\ref{thm:1.1} and \ref{thm:1.2} also hold under the pure-power decay conditions
\[
|u(x)|=O(|x|^{-\alpha}),\qquad
|\nabla Q(x)|=O(|x|^{-\beta}),\qquad
|\omega(x)|=O(|x|^{-\gamma}),
\]
with $\alpha\ge2/3$, $\beta\ge9/4$, and $\gamma>8/5$, respectively.

Our velocity criterion \eqref{eq:1.9} allows additional logarithmic growth factors without any smallness assumption on the implicit constant. In particular, the prescribed pointwise bound does not, in general, imply membership in $L^{9/2,\infty}(\mathbb R^3)$. Condition \eqref{eq:1.11} lowers the previous head-pressure gradient decay threshold from $5/2$ to $9/4$, corresponding to an improvement from the $L^{6/5,\infty}(\mathbb R^3)$
scale to the $L^{4/3,\infty}(\mathbb R^3)$ scale, while allowing logarithmic growth factors at the endpoint. Similarly, condition \eqref{eq:1.12} improves the vorticity decay threshold from $3/s_*$ to $8/5$, corresponding to the $L^{s_*,\infty}(\mathbb R^3)$ and $L^{15/8,\infty}(\mathbb R^3)$ scales, respectively.
\end{remark}

\section{Preliminaries}

Recalling that
\[
(u\cdot\nabla)u
=
\frac12\nabla|u|^2-u\times\omega,
\]
we rewrite the momentum equation in \eqref{eq:1.1} as
\begin{equation}\label{eq:2.1}
\nabla Q=u\times\omega-\nabla\times\omega.
\end{equation}
Taking the divergence, we obtain
\begin{equation}\label{eq:2.2}
\Delta Q-u\cdot\nabla Q=|\omega|^2.
\end{equation}

For solutions satisfying \eqref{eq:1.10}, it suffices to show that $\omega\equiv0$. Indeed, in this case, $u$ is harmonic, and the standard interior estimate together with \eqref{eq:1.10} gives
\[
|\nabla u(x)|
\le CR^{-5/2}\|u\|_{L^2(B_{2R})}
\longrightarrow0
\qquad\text{as } R\to+\infty.
\]
Thus both $u$ and $p$ are constant.

We begin with a localized Biot--Savart estimate relating the velocity to the vorticity.

\begin{lemma}\label{lem:2.1}
Let $(u,p)$ be a smooth solution of \eqref{eq:1.1} satisfying \eqref{eq:1.10}. Suppose that, for some $0\le d<1$,
\begin{equation}\label{eq:2.3}
\int_{B_R}|\omega|^2\,dx=O(R^d)
\qquad\text{as }R\to+\infty.
\end{equation}
Then there exists $\mathbf{b}\in\mathbb R^3$ such that, for every $d<a<1$ and $R>1$,
\begin{equation}\label{eq:2.4}
\|u-\mathbf{b}\|_{L^6(A_R)}^2
\le C_a\int_{\mathbb R^3}
\left(\frac{R|y|}{(R+|y|)^2}\right)^a
|\omega(y)|^2\,dy.
\end{equation}
\end{lemma}

\begin{proof}[Proof of Lemma~\ref{lem:2.1}]
We define $v$ through the Biot--Savart integral
\begin{equation}\label{eq:2.5}
v(x)=\frac{1}{4\pi}
\int_{\mathbb R^3}
\frac{\omega(y)\times(x-y)}{|x-y|^3}\,dy.
\end{equation}
For $x\in B_R$ and $S\ge2R$, we have $|x-y|\ge S/2$ for all $y\in A_S$. Hence, by H\"older's inequality and the growth assumption \eqref{eq:2.3},
\[
\int_{A_S}\frac{|\omega(y)|}{|x-y|^2}\,dy
\le CS^{-1/2}\|\omega\|_{L^2(A_S)}
\le CS^{(d-1)/2}.
\]
Summing over the dyadic annuli $A_{2^kR}$, we obtain
\begin{equation}\label{eq:2.6}
\begin{aligned}
\int_{\mathbb R^3\setminus B_{2R}}
\frac{|\omega(y)|}{|x-y|^2}\,dy
&=\sum_{k=1}^{\infty}
\int_{A_{2^kR}}\frac{|\omega(y)|}{|x-y|^2}\,dy\\
&\le C\sum_{k=1}^{\infty}(2^kR)^{(d-1)/2}\\
&\le CR^{(d-1)/2}.
\end{aligned}
\end{equation}
Here the series converges since $d<1$. Since $\omega$ is smooth and the kernel $|x-y|^{-2}$ is locally integrable, the integral in \eqref{eq:2.5}
is absolutely convergent.

Applying the Hardy--Littlewood--Sobolev inequality to the integral over $B_{2R}$ and using \eqref{eq:2.6} for the exterior contribution, we obtain
\begin{equation}\label{eq:2.7}
\begin{aligned}
\|v\|_{L^6(B_R)}
&\le C\|\omega\|_{L^2(B_{2R})}
+C\left\|
\int_{\mathbb R^3\setminus B_{2R}}
\frac{|\omega(y)|}{|\cdot-y|^2}\,dy
\right\|_{L^6(B_R)}\\
&\le C\|\omega\|_{L^2(B_{2R})}
+CR^{1/2}R^{(d-1)/2}\\
&\le CR^{d/2}.
\end{aligned}
\end{equation}
For $T>0$, let $v_T$ be defined by replacing $\omega$ with $\omega\mathbf{1}_{B_T}$ in \eqref{eq:2.5}. By \eqref{eq:2.6}, for every fixed $R>0$ and $T>2R$,
\[
\sup_{x\in B_R}|v(x)-v_T(x)|
\le CT^{(d-1)/2}\longrightarrow0
\qquad\text{as }T\to+\infty.
\]
Thus $v_T\to v$ locally uniformly. Since
\[
-\Delta v_T=\nabla\times(\omega\mathbf{1}_{B_T})
\]
in the sense of distributions, passing to the limit gives $-\Delta v=\nabla\times\omega=-\Delta u$. Hence, by Weyl's lemma, $u-v$ is harmonic. Moreover, by \eqref{eq:2.7} and \eqref{eq:1.10},
\[
\|u-v\|_{L^2(B_R)}
\le \|u\|_{L^2(B_R)}+CR^{1+d/2}
=o(R^{5/2}).
\]
The standard interior estimate for harmonic functions then gives, for each fixed $x\in\mathbb R^3$ and all sufficiently large $R$,
\[
|\nabla(u-v)(x)|
\le CR^{-5/2}\|u-v\|_{L^2(B_{2R})}
=o(1).
\]
Letting $R\to+\infty$, we obtain $\nabla(u-v)\equiv0$. Hence $u-v=\mathbf{b}$ for some $\mathbf{b}\in\mathbb R^3$.

We now estimate the $L^6$ norm of $v$ over $A_R$ by decomposing the integral in \eqref{eq:2.5} over the annuli $A_{2^kR}$, $k\in\mathbb Z$. For $|k|\le2$, we have $2^{-|k|/2}\ge1/2$, so the Hardy--Littlewood--Sobolev inequality gives
\begin{equation}\label{eq:2.8}
\left\|
\int_{A_{2^kR}}\frac{|\omega(y)|}{|\cdot-y|^2}\,dy
\right\|_{L^6(A_R)}
\le C2^{-|k|/2}\|\omega\|_{L^2(A_{2^kR})}.
\end{equation}
For $|k|>2$, we have
\[
|x-y|\ge c\max\{R,2^kR\}
\qquad\text{for }x\in A_R,\quad y\in A_{2^kR}.
\]
Hence, by H\"older's inequality,
\begin{equation}\label{eq:2.9}
\begin{aligned}
\left\|
\int_{A_{2^kR}}\frac{|\omega(y)|}{|\cdot-y|^2}\,dy
\right\|_{L^6(A_R)}
&\le C\frac{R^{1/2}(2^kR)^{3/2}}
{\max\{R,2^kR\}^2}
\|\omega\|_{L^2(A_{2^kR})}\\
&\le C2^{-|k|/2}\|\omega\|_{L^2(A_{2^kR})}.
\end{aligned}
\end{equation}
Combining \eqref{eq:2.8} and \eqref{eq:2.9}, we obtain
\[
\|v\|_{L^6(A_R)}
\le C\sum_{k\in\mathbb Z}
2^{-|k|/2}\|\omega\|_{L^2(A_{2^kR})}.
\]
Since $a<1$, the Cauchy--Schwarz inequality yields
\[
\begin{aligned}
\|v\|_{L^6(A_R)}^2
&\le C
\left(\sum_{k\in\mathbb Z}2^{-(1-a)|k|}\right)
\left(\sum_{k\in\mathbb Z}
2^{-a|k|}\int_{A_{2^kR}}|\omega(y)|^2\,dy\right)\\
&\le C_a\sum_{k\in\mathbb Z}
2^{-a|k|}\int_{A_{2^kR}}|\omega(y)|^2\,dy.
\end{aligned}
\]
Noting that
\[
2^{-a|k|}
\le C_a\left(\frac{R|y|}{(R+|y|)^2}\right)^a
\qquad\text{for }y\in A_{2^kR},
\]
and recalling that $v=u-\mathbf{b}$,
we obtain \eqref{eq:2.4}.
\end{proof}

\begingroup
\setlength{\abovedisplayskip}{6pt plus 2pt minus 3pt}
\setlength{\belowdisplayskip}{6pt plus 2pt minus 3pt}
For a positive function $f$ and $a\in\mathbb R$, we write $f(R)=R^{a+o(1)}$ if
\[
\frac{\log f(R)}{\log R}\to a
\qquad\text{as } R\to+\infty.
\]
In particular, $f(R)=R^{o(1)}$ means that this limit is zero. For a nonnegative function $f$, the bound $f(R)\le R^{a+o(1)}$ means that for every $\delta>0$ we have $f(R)\le R^{a+\delta}$ for all sufficiently large $R$.

We next record some elementary properties of the function $g$. For every $\varepsilon>0$ and all sufficiently large $r$, the assumption on $g$ gives
\[
-\frac{\varepsilon}{r}
\le \frac{g'(r)}{g(r)}
\le \frac{\varepsilon}{r}.
\]
Integrating over $[r,s]$, we obtain, for $s\ge r$ and $r$ sufficiently large,
\begin{equation}\label{eq:2.10}
\left(\frac{s}{r}\right)^{-\varepsilon}
\le \frac{g(s)}{g(r)}
\le \left(\frac{s}{r}\right)^\varepsilon.
\end{equation}
Fixing $r=r_\varepsilon$ sufficiently large in \eqref{eq:2.10} and taking logarithms, we obtain
\[
|\log g(s)|\le \varepsilon\log s+C_\varepsilon
\qquad\text{for } s\ge r_\varepsilon.
\]
Since $\varepsilon>0$ is arbitrary, $g(s)=s^{o(1)}$ as $s\to+\infty$.

Taking $r=2^j$ and $s=2^{j+1}$ in \eqref{eq:2.10} also gives
\[
\frac{g(2^{j+1})}{g(2^j)}\to 1
\qquad\text{as } j\to+\infty.
\]
For all sufficiently large $j$ and $2^j\le r\le 2^{j+1}$, \eqref{eq:2.10} with $\varepsilon=1$
gives $rg(r)\ge 2^jg(2^j)$. Hence
\[
\int_{2^j}^{2^{j+1}}\frac{dr}{rg(r)}
\le \frac{1}{2^jg(2^j)}\int_{2^j}^{2^{j+1}}dr
=\frac{1}{g(2^j)}.
\]
Consequently, the integral condition on $g$ yields
\begin{equation}\label{eq:2.11}
\sum_{j=1}^{\infty}\frac{1}{g(2^j)}=+\infty.
\end{equation}
\endgroup

The following discrete summation lemma will be used to deduce the vanishing of the vorticity.

\begin{lemma}\label{lem:2.2}
Let $g\in C^1([1,+\infty))$ be a positive function satisfying
\eqref{eq:1.8}, and let $\omega:\mathbb R^3\to\mathbb R^3$ be a smooth vector field satisfying \eqref{eq:2.3} for some $0\le d<1$. Suppose that, for some $d<a<1$ and all sufficiently large dyadic radii $R=2^j$,
\begin{equation}\label{eq:2.12}
\left(\int_{B_R}|\omega|^2\,dx\right)^2
\le Cg(R)\int_{\mathbb R^3}
\left(\frac{R|y|}{(R+|y|)^2}\right)^a
|\omega(y)|^2\,dy.
\end{equation}
Then $\omega\equiv0$.
\end{lemma}

\begin{proof}[Proof of Lemma~\ref{lem:2.2}]
Suppose, to the contrary, that $\omega\not\equiv0$. For $j\ge1$, let
\[
F_j:=\int_{B_{2^j}}|\omega|^2\,dx,
\]
and set $F_j=0$ for $j\le0$. By \eqref{eq:2.3}, we have $F_j=O(2^{dj})$.

For $R=2^j$ and $y\ne0$, we first note that
\[
\frac{2^j|y|}{(2^j+|y|)^2}
\le
\min\left\{\frac{|y|}{2^j},\frac{2^j}{|y|}\right\}.
\]
Thus, for $y\in B_2$,
\[
\left(\frac{2^j|y|}{(2^j+|y|)^2}\right)^a
\le C_a2^{-aj}.
\]
Moreover, for $y\in A_{2^k}$, $k\ge1$, we have $2^k\le |y|\le2^{k+1}$, and hence
\[
\left(\frac{2^j|y|}{(2^j+|y|)^2}\right)^a
\le C_a\min\{2^{k-j},2^{j-k}\}^a
=C_a2^{-a|j-k|}.
\]
Decomposing $\mathbb R^3$ into $B_2$ and the annuli $A_{2^k}$, $k\ge1$, we obtain
\[
\begin{aligned}
\int_{\mathbb R^3}
\left(\frac{2^j|y|}{(2^j+|y|)^2}\right)^a
|\omega(y)|^2\,dy
&\le C_a\left(
2^{-aj}\int_{B_2}|\omega|^2\,dy
+\sum_{k=1}^{\infty}2^{-a|j-k|}
\int_{A_{2^k}}|\omega|^2\,dy
\right)\\
&=C_a\sum_{k=0}^{\infty}
2^{-a|j-k|}(F_{k+1}-F_k),
\end{aligned}
\]
where we used $F_0=0$. Consequently, by \eqref{eq:2.12},
\begin{equation}\label{eq:2.13}
F_j^2\le Cg(2^j)\sum_{k\in\mathbb Z}
2^{-a|j-k|}(F_{k+1}-F_k)
\end{equation}
for all sufficiently large $j$.

We now define
\[
G_j:=\sum_{k\in\mathbb Z}2^{-a|j-k|}F_k,
\]
where the series converges by the condition $d<a$. Moreover,
\begin{equation}\label{eq:2.14}
G_{j+1}-G_j
=\sum_{k\in\mathbb Z}
2^{-a|j-k|}(F_{k+1}-F_k).
\end{equation}
Since $\omega\not\equiv0$, the sequence $F_j$ is nondecreasing and not identically zero. Thus, by the definition of $G_j$ and \eqref{eq:2.14},
\begin{equation}\label{eq:2.15}
0<G_j<G_{j+1}\le 2^aG_j.
\end{equation}
Combining \eqref{eq:2.13} and \eqref{eq:2.14}, and enlarging $C$ if necessary, we obtain
\begin{equation}\label{eq:2.16}
F_j\le Cg(2^j)^{1/2}(G_{j+1}-G_j)^{1/2}
\end{equation}
for every $j\ge1$.

By \eqref{eq:2.10} with $\varepsilon=a/2$, and enlarging $C$ if necessary, we have
\[
g(2^k)\le C2^{a|j-k|/2}g(2^j)
\qquad\text{for }j,k\ge1.
\]
On the other hand, by \eqref{eq:2.14},
\[
G_{k+1}-G_k
\le 2^{a|j-k|}(G_{j+1}-G_j).
\]
Applying these estimates to \eqref{eq:2.16}, we obtain
\[
\begin{aligned}
G_j
=\sum_{k=1}^{\infty}2^{-a|j-k|}F_k
&\le C\sum_{k=1}^{\infty}
2^{-a|j-k|}g(2^k)^{1/2}
(G_{k+1}-G_k)^{1/2}\\
&\le Cg(2^j)^{1/2}(G_{j+1}-G_j)^{1/2}
\sum_{k=1}^{\infty}2^{-a|j-k|/4}\\
&\le Cg(2^j)^{1/2}(G_{j+1}-G_j)^{1/2}.
\end{aligned}
\]
Squaring both sides and using \eqref{eq:2.15}, we obtain
\[
\frac{1}{g(2^j)}
\le C\frac{G_{j+1}-G_j}{G_j^2}
\le C\left(\frac{1}{G_j}-\frac{1}{G_{j+1}}\right).
\]
Summing over $j$ gives
\[
\sum_{j=1}^{\infty}\frac{1}{g(2^j)}
\le \frac{C}{G_1}<+\infty,
\]
which contradicts \eqref{eq:2.11}. Hence $\omega\equiv0$.
\end{proof}

\section{Proofs of the main results}

Let $\phi\in C_c^\infty(\mathbb R^3)$ be a radially nonincreasing cutoff function satisfying
\[
0\le\phi\le1,\qquad
\phi=1\ \text{in }B_1,\qquad
\phi=0\ \text{outside }B_2.
\]
For $R>0$, we set $\phi_R(x):=\phi(x/R)$. Then
\[
|\nabla\phi_R|\le \frac{C}{R}\mathbf{1}_{A_R},
\qquad
|\Delta\phi_R|\le \frac{C}{R^2}\mathbf{1}_{A_R},
\]
where $C>0$ is independent of $R$.

We first establish an exterior flux estimate relating the vorticity inside a ball to the gradient of the head pressure outside the ball.

\begin{proposition}\label{prop:3.1}
Let $(u,p)$ be a smooth solution of \eqref{eq:1.1} satisfying \eqref{eq:1.10}. Suppose that
\begin{equation}\label{eq:3.1}
\lim_{R\to+\infty}
R\int_{|x|>R}|\nabla Q|^2\,dx=0.
\end{equation}
Then, for every $R>1$,
\begin{equation}\label{eq:3.2}
\left(\int_{B_R}|\omega|^2\,dx\right)^2
\le C\left(R+\frac{1}{R}\int_{A_R}|u|\,dx\right)
\int_{|x|>R}|\nabla Q|^2\,dx.
\end{equation}
\end{proposition}

\begin{proof}[Proof of Proposition~\ref{prop:3.1}]
Fix $R>1$ and $S>4R$. We set
\[
z(x):=\frac{1}{|A_S|}\int_{A_S}Q(y)\,dy-Q(x).
\]
For $\tau>0$, we introduce the smooth function
\[
b_\tau(t):=t-\tau\arctan\frac{t}{\tau},
\qquad t\in\mathbb R.
\]
A direct calculation gives
\[
b_\tau'(t)=\frac{t^2}{t^2+\tau^2}\ge0,
\qquad
|b_\tau''(t)|\le\frac{C}{\tau},
\qquad
|t-b_\tau(t)|\le C\tau.
\]
Moreover, since $b_\tau(0)=0$, integrating $b_\tau'$ over the interval between $0$ and $t$ gives
\[
|b_\tau(t)|
=\left|\int_0^t\frac{s^2}{s^2+\tau^2}\,ds\right|
\le\frac{1}{\tau^2}\left|\int_0^t s^2\,ds\right|
=\frac{|t|^3}{3\tau^2}.
\]

By the definition of $z$ and \eqref{eq:2.2}, we have
\begin{equation}\label{eq:3.3}
-\Delta z+u\cdot\nabla z=|\omega|^2.
\end{equation}
The chain rule therefore gives
\begin{equation}\label{eq:3.4}
\begin{aligned}
-\Delta b_\tau(z)+u\cdot\nabla b_\tau(z)
&=b_\tau'(z)(-\Delta z+u\cdot\nabla z)
-b_\tau''(z)|\nabla z|^2\\
&=b_\tau'(z)|\omega|^2
-b_\tau''(z)|\nabla Q|^2.
\end{aligned}
\end{equation}
Testing \eqref{eq:3.3} against $\phi_R$ and integrating by parts, using $\nabla\cdot u=0$, we obtain
\begin{equation}\label{eq:3.5}
\int_{\mathbb R^3}\phi_R|\omega|^2\,dx
=-\int_{\mathbb R^3}
z(\Delta\phi_R+u\cdot\nabla\phi_R)\,dx.
\end{equation}
Similarly, testing \eqref{eq:3.4} against $\phi_S-\phi_R$ and integrating by parts, we obtain
\begin{equation}\label{eq:3.6}
\begin{aligned}
&\int_{\mathbb R^3}
(\phi_S-\phi_R)b_\tau'(z)|\omega|^2\,dx\\
&\quad=-\int_{\mathbb R^3}
b_\tau(z)\bigl(\Delta(\phi_S-\phi_R)
+u\cdot\nabla(\phi_S-\phi_R)\bigr)\,dx\\
&\qquad+\int_{\mathbb R^3}
(\phi_S-\phi_R)b_\tau''(z)|\nabla Q|^2\,dx.
\end{aligned}
\end{equation}
Adding \eqref{eq:3.5} and \eqref{eq:3.6}, and collecting the terms involving $\phi_R$, we obtain
\begin{equation}\label{eq:3.7}
\begin{aligned}
&\int_{\mathbb R^3}
\bigl(\phi_R+(\phi_S-\phi_R)b_\tau'(z)\bigr)
|\omega|^2\,dx\\
&\quad=
-\int_{\mathbb R^3}
(z-b_\tau(z))(\Delta\phi_R+u\cdot\nabla\phi_R)\,dx\\
&\qquad
-\int_{\mathbb R^3}
b_\tau(z)(\Delta\phi_S+u\cdot\nabla\phi_S)\,dx\\
&\qquad
+\int_{\mathbb R^3}
(\phi_S-\phi_R)b_\tau''(z)|\nabla Q|^2\,dx\\
&\quad=:I_1+I_2+I_3.
\end{aligned}
\end{equation}

We first estimate $I_1$. Using $|z-b_\tau(z)|\le C\tau$ and the estimates for $\phi_R$, we obtain
\begin{equation}\label{eq:3.8}
|I_1|
\le C\tau\int_{A_R}
\left(\frac{1}{R^2}+\frac{|u|}{R}\right)dx
\le C\tau
\left(R+\frac{1}{R}\int_{A_R}|u|\,dx\right).
\end{equation}
To estimate $I_2$, we note that $z$ has zero mean over $A_S$. The Sobolev--Poincar\'e inequality therefore gives
\[
\|z\|_{L^6(A_S)}
\le C\|\nabla Q\|_{L^2(A_S)}.
\]
Using $|b_\tau(z)|\le C\tau^{-2}|z|^3$ and H\"older's inequality, we obtain
\begin{equation}\label{eq:3.9}
\begin{aligned}
|I_2|
&\le \frac{C}{\tau^2}
\left(
\frac{1}{S^2}\int_{A_S}|z|^3\,dx
+\frac{1}{S}\int_{A_S}|u||z|^3\,dx
\right)\\
&\le \frac{C}{\tau^2}
\left(S^{-1/2}+\frac{1}{S}\|u\|_{L^2(A_S)}\right)
\|\nabla Q\|_{L^2(A_S)}^3\\
&\le \frac{C}{\tau^2}
\left(S^{-2}+S^{-5/2}\|u\|_{L^2(A_S)}\right)
\left(S\int_{|x|>S}|\nabla Q|^2\,dx\right)^{3/2}.
\end{aligned}
\end{equation}
Finally, since $0\le\phi_S-\phi_R\le1$, $\phi_S-\phi_R=0$ in $B_R$, and $|b_\tau''(z)|\le C/\tau$, we have
\begin{equation}\label{eq:3.10}
|I_3|
\le\frac{C}{\tau}
\int_{\mathbb R^3}
(\phi_S-\phi_R)|\nabla Q|^2\,dx
\le\frac{C}{\tau}\int_{|x|>R}|\nabla Q|^2\,dx.
\end{equation}
On the other hand, the nonnegativity of $\phi_S-\phi_R$ and $b_\tau'$, together with $\phi_R=1$ in $B_R$, gives
\[
\int_{B_R}|\omega|^2\,dx
\le\int_{\mathbb R^3}
\bigl(\phi_R+(\phi_S-\phi_R)b_\tau'(z)\bigr)
|\omega|^2\,dx.
\]
Combining this with \eqref{eq:3.7}--\eqref{eq:3.10}, we obtain
\begin{equation}\label{eq:3.11}
\begin{aligned}
\int_{B_R}|\omega|^2\,dx
&\le C\tau
\left(R+\frac{1}{R}\int_{A_R}|u|\,dx\right)
+\frac{C}{\tau}\int_{|x|>R}|\nabla Q|^2\,dx\\
&\quad+\frac{C}{\tau^2}
\left(S^{-2}+S^{-5/2}\|u\|_{L^2(A_S)}\right)
\left(S\int_{|x|>S}|\nabla Q|^2\,dx\right)^{3/2}.
\end{aligned}
\end{equation}

By \eqref{eq:1.10}, we have
\[
S^{-5/2}\|u\|_{L^2(A_S)}\longrightarrow0
\qquad\text{as }S\to+\infty.
\]
Together with \eqref{eq:3.1}, this implies that the last term on the right-hand side of \eqref{eq:3.11} tends to zero for each fixed $\tau>0$. Letting $S\to+\infty$ in \eqref{eq:3.11}, we obtain
\[
\int_{B_R}|\omega|^2\,dx
\le C\tau\left(R+\frac{1}{R}\int_{A_R}|u|\,dx\right)
+\frac{C}{\tau}\int_{|x|>R}|\nabla Q|^2\,dx.
\]
If $\int_{|x|>R}|\nabla Q|^2\,dx=0$, then letting $\tau\to0$ yields \eqref{eq:3.2}. Otherwise, choosing
\[
\tau=
\left(
\frac{\displaystyle\int_{|x|>R}|\nabla Q|^2\,dx}
{\displaystyle R+\frac{1}{R}\int_{A_R}|u|\,dx}
\right)^{1/2},
\]
we obtain
\[
\int_{B_R}|\omega|^2\,dx
\le C
\left(R+\frac{1}{R}\int_{A_R}|u|\,dx\right)^{1/2}
\left(\int_{|x|>R}|\nabla Q|^2\,dx\right)^{1/2}.
\]
Squaring both sides yields \eqref{eq:3.2}, as desired.
\end{proof}

We next estimate the gradient of the head pressure in an exterior region in terms of the velocity and the vorticity.

\begin{proposition}\label{prop:3.2}
Let $(u,p)$ be a smooth solution of \eqref{eq:1.1}. Then, for every $R>1$,
\begin{equation}\label{eq:3.12}
\int_{|x|>2R}|\nabla Q|^2\,dx
\le C\int_{|x|>R}
\left(|u|^2+|x|^{-2}\right)|\omega|^2\,dx.
\end{equation}
\end{proposition}

\begin{proof}[Proof of Proposition~\ref{prop:3.2}]
Let $\chi\in C_c^\infty(\mathbb R^3)$ be a nonnegative cutoff function. Taking the scalar product of \eqref{eq:2.1} with $\chi^2\nabla Q$ and integrating over $\mathbb R^3$, we obtain
\begin{equation}\label{eq:3.13}
\begin{aligned}
\int_{\mathbb R^3}\chi^2|\nabla Q|^2\,dx
&=\int_{\mathbb R^3}\chi^2(u\times\omega)\cdot\nabla Q\,dx
-\int_{\mathbb R^3}(\nabla\times\omega)\cdot
(\chi^2\nabla Q)\,dx\\
&=\int_{\mathbb R^3}\chi^2(u\times\omega)\cdot\nabla Q\,dx
-\int_{\mathbb R^3}\omega\cdot
\bigl(\nabla\times(\chi^2\nabla Q)\bigr)\,dx\\
&=\int_{\mathbb R^3}\chi^2(u\times\omega)\cdot\nabla Q\,dx
-\int_{\mathbb R^3}\omega\cdot
(\nabla(\chi^2)\times\nabla Q)\,dx\\
&=\int_{\mathbb R^3}\chi^2(u\times\omega)\cdot\nabla Q\,dx
-2\int_{\mathbb R^3}\chi\omega\cdot
(\nabla\chi\times\nabla Q)\,dx.
\end{aligned}
\end{equation}
Applying Young's inequality to the two terms on the right-hand side of \eqref{eq:3.13}, we obtain
\[
\begin{aligned}
\int_{\mathbb R^3}\chi^2|\nabla Q|^2\,dx
&\le \int_{\mathbb R^3}\chi^2|u||\omega||\nabla Q|\,dx
+2\int_{\mathbb R^3}\chi|\omega||\nabla\chi||\nabla Q|\,dx\\
&\le\frac12\int_{\mathbb R^3}\chi^2|\nabla Q|^2\,dx
+C\int_{\mathbb R^3}
\left(\chi^2|u|^2+|\nabla\chi|^2\right)|\omega|^2\,dx.
\end{aligned}
\]
Absorbing the first term on the right-hand side, we obtain
\begin{equation}\label{eq:3.14}
\int_{\mathbb R^3}\chi^2|\nabla Q|^2\,dx
\le C\int_{\mathbb R^3}
\left(\chi^2|u|^2+|\nabla\chi|^2\right)|\omega|^2\,dx.
\end{equation}

We now fix $R>1$ and $S>4R$, and choose
\[
\chi:=(1-\phi_R)\phi_S.
\]
By the definition of $\chi$ and the estimates for the cutoff functions, we have
\[
0\le\chi\le\mathbf{1}_{\{|x|>R\}},
\qquad
|\nabla\chi|\le C|x|^{-1}\mathbf{1}_{\{|x|>R\}}.
\]
Moreover, $\chi=1$ in $B_S\setminus B_{2R}$. Consequently, \eqref{eq:3.14} gives
\[
\int_{2R<|x|<S}|\nabla Q|^2\,dx
\le\int_{\mathbb R^3}\chi^2|\nabla Q|^2\,dx
\le C\int_{|x|>R}
\left(|u|^2+|x|^{-2}\right)|\omega|^2\,dx.
\]
Letting $S\to+\infty$ and applying the monotone convergence theorem, we obtain \eqref{eq:3.12}.
\end{proof}

\begin{proof}[Proof of Theorem~\ref{thm:1.1}]
By the velocity decay assumption and $g(r)=r^{o(1)}$, for every $\varepsilon>0$ and all sufficiently large $|x|$,
we have
\[
|u(x)|\le C_\varepsilon|x|^{-2/3+\varepsilon}.
\]
Fixing $0<\varepsilon<1/15$, we obtain $u(x)\to0$ as $|x|\to+\infty$ and, for sufficiently large $R$,
\[
\int_{|x|>R}|u|^5\,dx
\le C_\varepsilon\int_R^\infty
r^{-4/3+5\varepsilon}\,dr<+\infty.
\]
Since $u$ is smooth, it follows that $u\in L^5(\mathbb R^3)$. Moreover, the boundedness of $u$ gives
\[
\int_{B_R}|u|^2\,dx\le CR^3=o(R^5),
\]
so that \eqref{eq:1.10} is satisfied.

We first establish a preliminary bound for the vorticity. Let
\[
p_0:=\sum_{i,j=1}^3 R_iR_j(u_i u_j),
\]
where $R_i$ denotes the $i$-th Riesz transform. By the Calder\'on--Zygmund inequality, $p_0\in L^{5/2}(\mathbb R^3)$. Moreover, since
\[
-\Delta p
=\sum_{i,j=1}^3\partial_i\partial_j(u_i u_j)
=-\Delta p_0,
\]
the difference $p-p_0$ is harmonic by Weyl's lemma.

Let $\rho\in C_c^\infty(\mathbb R^3)$ be a nonnegative radial function satisfying
\[
\int_{\mathbb R^3}\rho(x)\,dx=1,
\]
and set $\rho_T(x):=T^{-3}\rho(x/T)$. Since $\nabla(p-p_0)$ is harmonic, the mean-value property gives
\[
\nabla(p-p_0)(x)
=\rho_T*\nabla(p-p_0)(x).
\]
Using \eqref{eq:1.1}, we obtain
\[
\nabla(p-p_0)
=\Delta u-\nabla\cdot(u\otimes u)-\nabla p_0.
\]
Transferring the derivatives to $\rho_T$ and applying H\"older's inequality, we have
\[
\begin{aligned}
|\nabla(p-p_0)(x)|
&\le \|\Delta\rho_T\|_{L^{5/4}(\mathbb R^3)}
\|u\|_{L^5(\mathbb R^3)}
+C\|\nabla\rho_T\|_{L^{5/3}(\mathbb R^3)}
\left(\|u\|_{L^5(\mathbb R^3)}^2
+\|p_0\|_{L^{5/2}(\mathbb R^3)}\right)\\
&\le CT^{-13/5}\|u\|_{L^5(\mathbb R^3)}
+CT^{-11/5}
\left(\|u\|_{L^5(\mathbb R^3)}^2
+\|p_0\|_{L^{5/2}(\mathbb R^3)}\right).
\end{aligned}
\]
Letting $T\to+\infty$, we obtain $\nabla(p-p_0)\equiv0$. Subtracting a constant from $p$, we may therefore assume that $p=p_0$. Since $p=p_0\in L^{5/2}(\mathbb R^3)$ and $u\in L^5(\mathbb R^3)$, the definition $Q=p+\frac12|u|^2$ gives
\[
Q\in L^{5/2}(\mathbb R^3).
\]

Testing \eqref{eq:2.2} against $\phi_R$ and integrating by parts, we obtain
\[
\int_{\mathbb R^3}\phi_R|\omega|^2\,dx
=\int_{\mathbb R^3}
Q(\Delta\phi_R+u\cdot\nabla\phi_R)\,dx.
\]
By H\"older's inequality and the estimates for $\phi_R$, we have
\begin{equation}\label{eq:3.15}
\int_{B_R}|\omega|^2\,dx
\le C R^{-1/5}\|Q\|_{L^{5/2}(A_R)}
+C R^{1/5}
\|Q\|_{L^{5/2}(A_R)}\|u\|_{L^5(A_R)}
\le CR^{1/5}.
\end{equation}

We next estimate the gradient of the head pressure in the exterior region. Taking $\varepsilon=1/2$ in \eqref{eq:2.10}, we obtain, for $|x|\ge R$ and all sufficiently large $R$,
\[
g(|x|)\le g(R)\left(\frac{|x|}{R}\right)^{1/2}.
\]
Combining this with the velocity decay assumption, we have
\[
\begin{aligned}
|u(x)|^2
&\le C|x|^{-4/3}g(|x|)^{2/3}\\
&\le C|x|^{-4/3}g(R)^{2/3}
\left(\frac{|x|}{R}\right)^{1/3}\\
&=CR^{-4/3}g(R)^{2/3}\frac{R}{|x|}.
\end{aligned}
\]
Since $g(R)=R^{o(1)}$, we obtain
\begin{equation}\label{eq:3.16}
|u(x)|^2+|x|^{-2}
\le CR^{-4/3}g(R)^{2/3}\frac{R}{|x|}.
\end{equation}
Applying Proposition~\ref{prop:3.2} and decomposing the exterior region into dyadic annuli, we obtain
\begin{equation}\label{eq:3.17}
\begin{aligned}
\int_{|x|>2R}|\nabla Q|^2\,dx
&\le C\int_{|x|>R}
\left(|u|^2+|x|^{-2}\right)|\omega|^2\,dx\\
&\le CR^{-4/3}g(R)^{2/3}
\int_{|x|>R}\frac{R}{|x|}|\omega|^2\,dx\\
&\le CR^{-4/3}g(R)^{2/3}
\sum_{k=0}^{\infty}2^{-k}
\int_{A_{2^kR}}|\omega|^2\,dx.
\end{aligned}
\end{equation}
By \eqref{eq:3.15},
\[
\sum_{k=0}^{\infty}2^{-k}
\int_{A_{2^kR}}|\omega|^2\,dx
\le C\sum_{k=0}^{\infty}2^{-k}(2^kR)^{1/5}
\le CR^{1/5}.
\]
Consequently, \eqref{eq:3.17} yields
\begin{equation}\label{eq:3.18}
\int_{|x|>2R}|\nabla Q|^2\,dx
\le CR^{-17/15}g(R)^{2/3}.
\end{equation}
Since $g(R)=R^{o(1)}$, \eqref{eq:3.18} gives
\[
2R\int_{|x|>2R}|\nabla Q|^2\,dx
\le CR^{-2/15}g(R)^{2/3}
\longrightarrow0
\qquad\text{as }R\to+\infty.
\]
Thus the assumptions of Proposition~\ref{prop:3.1} are satisfied.

Moreover, by the velocity decay assumption and \eqref{eq:2.10}, for all sufficiently large $R$,
\begin{equation}\label{eq:3.19}
2R+\frac{1}{2R}\int_{A_{2R}}|u|\,dx
\le C\left(R+R^{4/3}g(R)^{1/3}\right)
\le CR^{4/3}g(R)^{1/3}.
\end{equation}
Applying Proposition~\ref{prop:3.1} with radius $2R$, we obtain
\[
\begin{aligned}
\left(\int_{B_R}|\omega|^2\,dx\right)^2
&\le\left(\int_{B_{2R}}|\omega|^2\,dx\right)^2\\
&\le C\left(2R+\frac{1}{2R}\int_{A_{2R}}|u|\,dx\right)
\int_{|x|>2R}|\nabla Q|^2\,dx.
\end{aligned}
\]
Using \eqref{eq:3.17} and \eqref{eq:3.19}, we obtain
\begin{equation}\label{eq:3.20}
\begin{aligned}
\left(\int_{B_R}|\omega|^2\,dx\right)^2
&\le CR^{4/3}g(R)^{1/3}
R^{-4/3}g(R)^{2/3}
\sum_{k=0}^{\infty}2^{-k}
\int_{A_{2^kR}}|\omega|^2\,dx\\
&=Cg(R)\sum_{k=0}^{\infty}
2^{-k}\int_{A_{2^kR}}|\omega|^2\,dx.
\end{aligned}
\end{equation}
For $y\in A_{2^kR}$, $k\ge0$, we have
\[
2^{-k}
\le C\left(\frac{R|y|}{(R+|y|)^2}\right)^{1/2}.
\]
Hence \eqref{eq:3.20} gives
\[
\left(\int_{B_R}|\omega|^2\,dx\right)^2
\le Cg(R)\int_{\mathbb R^3}
\left(\frac{R|y|}{(R+|y|)^2}\right)^{1/2}
|\omega(y)|^2\,dy.
\]
Together with \eqref{eq:3.15}, this allows us to apply Lemma~\ref{lem:2.2} with growth exponent $1/5$ and $a=1/2$, yielding $\omega\equiv0$. Thus $u$ is harmonic.
Since $u$ vanishes at infinity, we conclude that $u\equiv0$ and $p$ is constant.
\end{proof}

\begin{proof}[Proof of Theorem~\ref{thm:1.2}]
Suppose that $\omega\not\equiv0$.

\medskip
\noindent\textbf{Case (i): \eqref{eq:1.11}.}
By the gradient decay assumption and \eqref{eq:2.10} with $\varepsilon=1$, for all sufficiently large $R$, we have
\begin{equation}\label{eq:3.21}
\begin{aligned}
\int_{|x|>R}|\nabla Q|^2\,dx
&\le C\int_R^\infty r^{-5/2}g(r)^{1/2}\,dr\\
&\le CR^{-1/2}g(R)^{1/2}
\int_R^\infty r^{-2}\,dr\\
&\le CR^{-3/2}g(R)^{1/2}.
\end{aligned}
\end{equation}
Since $g(R)=R^{o(1)}$, the assumption \eqref{eq:3.1} of Proposition~\ref{prop:3.1} is satisfied. Moreover, by H\"older's inequality and \eqref{eq:1.10},
\[
R+\frac{1}{R}\int_{A_R}|u|\,dx
\le R+CR^{1/2}\|u\|_{L^2(A_R)}
=o(R^3).
\]
Applying Proposition~\ref{prop:3.1} and using \eqref{eq:3.21}, we obtain
\begin{equation}\label{eq:3.22}
\begin{aligned}
\int_{B_R}|\omega|^2\,dx
&\le C\left(R+\frac{1}{R}\int_{A_R}|u|\,dx\right)^{1/2}
\left(\int_{|x|>R}|\nabla Q|^2\,dx\right)^{1/2}\\
&\le CR^{3/2}R^{-3/4}g(R)^{1/4}\\
&\le CR^{5/6}.
\end{aligned}
\end{equation}
Thus, by Lemma~\ref{lem:2.1} with growth exponent $5/6$, there exists $\mathbf b\in\mathbb R^3$ such that $u=\mathbf b+v$, where $v$ is given by \eqref{eq:2.5}. By \eqref{eq:2.7}, we have
\[
\|v\|_{L^6(B_R)}\le CR^{5/12}.
\]
Consequently,
\[
R+\frac{1}{R}\int_{A_R}|u|\,dx
\le C\left(
R+|\mathbf{b}|R^2
+R^{3/2}\|v\|_{L^6(A_R)}
\right)
\le CR^2.
\]
Applying Proposition~\ref{prop:3.1} once again and using \eqref{eq:3.21}, we obtain the improved estimate
\begin{equation}\label{eq:3.23}
\begin{aligned}
\int_{B_R}|\omega|^2\,dx
&\le C\left(R+\frac{1}{R}\int_{A_R}|u|\,dx\right)^{1/2}
\left(\int_{|x|>R}|\nabla Q|^2\,dx\right)^{1/2}\\
&\le CR\cdot R^{-3/4}g(R)^{1/4}\\
&=CR^{1/4}g(R)^{1/4}.
\end{aligned}
\end{equation}

We next show that $\mathbf{b}=0$. Suppose, to the contrary, that $\mathbf{b}\ne0$. After a rotation of coordinates, we may assume that
$\mathbf{b}=b\mathbf{e}_3$ for some $b>0$. By the gradient decay assumption and \eqref{eq:2.10} with $\varepsilon=1$, for every $\theta\in\mathbb S^2$ and all sufficiently large $r$, we have
\[
\begin{aligned}
\int_r^\infty|\nabla Q(s\theta)|\,ds
&\le C\int_r^\infty s^{-9/4}g(s)^{1/4}\,ds\\
&\le Cr^{-1/4}g(r)^{1/4}\int_r^\infty s^{-2}\,ds\\
&\le Cr^{-5/4}g(r)^{1/4}.
\end{aligned}
\]
Thus $Q(r\theta)$ converges uniformly in $\theta$ as $r\to+\infty$. Moreover,
\[
\sup_{|x|=r}Q(x)-\inf_{|x|=r}Q(x)
\le Cr\sup_{|x|=r}|\nabla Q(x)|
\longrightarrow0.
\]
Hence $Q$ converges to a constant at infinity. Subtracting this constant from $p$, we may assume that $Q$ vanishes at infinity. By the maximum principle applied to \eqref{eq:2.2}, we have $Q\le0$ in $\mathbb R^3$. Since $\omega\not\equiv0$, the strong maximum principle further yields $Q<0$ in $\mathbb R^3$. Consequently,
\begin{equation}\label{eq:3.24}
-\Delta|Q|+u\cdot\nabla|Q|=|\omega|^2
\qquad\text{in }\mathbb R^3.
\end{equation}
Moreover, for all sufficiently large $|x|$, we have
\begin{equation}\label{eq:3.25}
|Q(x)|\le C|x|^{-5/4}g(|x|)^{1/4}.
\end{equation}

We define
\[
d:=\limsup_{R\to+\infty}
\frac{\log\left(\int_{B_R}|\omega|^2\,dx\right)}
{\log R}.
\]
Since $\omega\not\equiv0$, \eqref{eq:3.23} gives $0\le d\le1/4$. By the definition of $d$, for every $0<\varepsilon<1-d$, we have
\[
\int_{B_R}|\omega|^2\,dx=O(R^{d+\varepsilon}).
\]
Applying \eqref{eq:2.7} with the growth exponent $d+\varepsilon$, we obtain
\begin{equation}\label{eq:3.26}
\int_{B_R}|\omega|^2\,dx\le R^{d+o(1)},
\qquad
\|v\|_{L^6(B_R)}^2\le R^{d+o(1)}.
\end{equation}
Writing $x=(x',x_3)\in\mathbb R^2\times\mathbb R$, we set $Z=R^{5/3}$ and consider the cylinder
\[
\mathcal C_R:=\{x:|x'|<2R,\ |x_3|<2Z\}.
\]

We claim that
\begin{equation}\label{eq:3.27}
\int_{\mathcal C_R}|v|^2\,dx
\le R^2Z^{d+o(1)}.
\end{equation}
To see this, set $w=\phi_{4Z}v$. Since $\nabla\cdot v=0$ and $\nabla\times v=\omega$, the div--curl identity, H\"older's inequality, and \eqref{eq:3.26} give
\[
\begin{aligned}
\int_{\mathbb R^3}|\nabla w|^2\,dx
&=\int_{\mathbb R^3}
\left(|\nabla\times w|^2+|\nabla\cdot w|^2\right)dx\\
&\le C\int_{B_{8Z}}|\omega|^2\,dx
+CZ^{-2}\int_{B_{8Z}}|v|^2\,dx\\
&\le C\int_{B_{8Z}}|\omega|^2\,dx
+C\|v\|_{L^6(B_{8Z})}^2\\
&\le Z^{d+o(1)}.
\end{aligned}
\]
Moreover, since $w=0$ outside $B_{8Z}$, the fundamental theorem of calculus and the Cauchy--Schwarz inequality give, for $\theta'\in\mathbb S^1$
and $0<r<2R$,
\[
|w(r\theta',x_3)|^2
\le \log\frac{8Z}{r}
\int_r^{8Z}|\partial_s w(s\theta',x_3)|^2s\,ds.
\]
Integrating over $\mathcal C_R$ in cylindrical coordinates
and using $w=v$ in $\mathcal C_R$, we obtain
\[
\int_{\mathcal C_R}|v|^2\,dx
\le CR^2\log R
\int_{\mathbb R^3}|\nabla w|^2\,dx
\le R^2Z^{d+o(1)},
\]
which proves \eqref{eq:3.27}.

Let $\eta\in C_c^\infty(\mathbb R^2)$ and $\xi\in C_c^\infty(\mathbb R)$ be cutoff functions satisfying $0\le\eta,\xi\le1$ and
\[
\eta(x')=
\begin{cases}
1, & |x'|\le1,\\
0, & |x'|\ge2,
\end{cases}
\qquad
\xi(x_3)=
\begin{cases}
1, & |x_3|\le1,\\
0, & |x_3|\ge2.
\end{cases}
\]
We set
\[
\chi(x):=\eta\left(\frac{x'}{R}\right)
\xi\left(\frac{x_3}{Z}\right),
\qquad
\Phi(x):=\chi(x)^2
\left(3+\frac{\operatorname{arsinh}(x_3/R)}{\log R}\right),
\]
where $\operatorname{arsinh}t=\log(t+\sqrt{1+t^2})$ is the inverse hyperbolic sine function.
For all sufficiently large $R$, we have $\Phi\ge0$, $\Phi\ge1$ in $B_R$, and
\[
|\Delta\Phi|\le CR^{-2}\mathbf{1}_{\mathcal C_R},
\qquad
|\nabla\Phi|\le CR^{-1}\chi.
\]
Furthermore, differentiating $\Phi$ with respect to $x_3$, we obtain
\begin{equation}\label{eq:3.28}
\begin{aligned}
\partial_3\Phi
&=2\chi\partial_3\chi
\left(3+\frac{\operatorname{arsinh}(x_3/R)}{\log R}\right)
+\frac{\chi^2}{\sqrt{R^2+x_3^2}\log R}\\
&\ge
\frac{c\chi^2}{(R+|x|)\log R}
-\frac{C}{Z}
\mathbf{1}_{\mathcal C_R\cap\{|x_3|>Z\}},
\end{aligned}
\end{equation}
where we used
\[
|\partial_3\chi|
\le \frac{C}{Z}
\mathbf{1}_{\mathcal C_R\cap\{|x_3|>Z\}}.
\]

Testing \eqref{eq:3.24} against $\Phi$ and integrating by parts, using $\nabla\cdot u=0$ and $u=b\mathbf e_3+v$, we obtain
\[
\int_{\mathbb R^3}\Phi|\omega|^2\,dx
+b\int_{\mathbb R^3}|Q|\partial_3\Phi\,dx
=-\int_{\mathbb R^3}|Q|(\Delta\Phi+v\cdot\nabla\Phi)\,dx.
\]
Since $|\nabla\Phi|\le CR^{-1}\chi$, Young's inequality gives
\[
\begin{aligned}
|Q||v\cdot\nabla\Phi|
&\le \frac{C}{R}|Q||v|\chi\\
&\le \frac{cb|Q|\chi^2}{2(R+|x|)\log R}
+\frac{C\log R}{R^2}(R+|x|)|Q||v|^2.
\end{aligned}
\]
Using \eqref{eq:3.28} and absorbing the first term on the right-hand side of the above inequality, we obtain
\begin{equation}\label{eq:3.29}
\begin{aligned}
\int_{B_R}|\omega|^2\,dx
&\le \frac{C}{R^2}\int_{\mathcal C_R}|Q|\,dx
+\frac{C}{Z}
\int_{\mathcal C_R\cap\{|x_3|>Z\}}|Q|\,dx\\
&\quad+\frac{C\log R}{R^2}
\int_{\mathcal C_R}(R+|x|)|Q||v|^2\,dx.
\end{aligned}
\end{equation}
Let $R\le T\le Z$ and $|x_3|>T$. Since $|x|\ge |x_3|>T$, \eqref{eq:3.25} and \eqref{eq:2.10} with $\varepsilon=1/2$ yield
\[
|Q(x)|\le CT^{-1/8}g(T)^{1/4}|x_3|^{-9/8}.
\]
Hence
\[
\int_{\mathcal C_R\cap\{|x_3|>T\}}|Q|\,dx
\le CR^2T^{-1/8}g(T)^{1/4}\int_T^{2Z}s^{-9/8}\,ds
\le CR^2T^{-1/4}g(T)^{1/4}.
\]
Taking $T=R$ and $T=Z$ in turn and using \eqref{eq:3.25} together with $g(r)=r^{o(1)}$, we obtain
\[
\begin{aligned}
\int_{\mathcal C_R}|Q|\,dx
&\le \int_{B_{3R}}|Q|\,dx
+\int_{\mathcal C_R\cap\{|x_3|>R\}}|Q|\,dx\\
&\le \int_{B_{3R}}|Q|\,dx+CR^{7/4}g(R)^{1/4}
\le R^{7/4+o(1)}
\end{aligned}
\]
and
\[
\int_{\mathcal C_R\cap\{|x_3|>Z\}}|Q|\,dx
\le CR^2Z^{-1/4}g(Z)^{1/4}\le R^2Z^{-1/4+o(1)}.
\]
Moreover, \eqref{eq:3.25} gives
\[
\|Q\|_{L^{3/2}(B_R)}
\le R^{3/4+o(1)}.
\]
Hence, by H\"older's inequality and \eqref{eq:3.26}, we obtain
\[
\int_{B_R}(R+|x|)|Q||v|^2\,dx
\le 2R\|Q\|_{L^{3/2}(B_R)}
\|v\|_{L^6(B_R)}^2
\le R^{7/4+d+o(1)}.
\]
On the other hand, by \eqref{eq:3.25} and \eqref{eq:3.27},
\[
\begin{aligned}
\int_{\mathcal C_R\setminus B_R}
(R+|x|)|Q||v|^2\,dx
&\le R^{-1/4+o(1)}
\int_{\mathcal C_R}|v|^2\,dx\\
&\le R^{7/4+o(1)}Z^{d+o(1)}.
\end{aligned}
\]
Substituting these estimates into \eqref{eq:3.29} and using $Z=R^{5/3}$ and $d\ge0$, we obtain
\begin{equation}\label{eq:3.30}
\begin{aligned}
\int_{B_R}|\omega|^2\,dx
&\le R^{-1/4+o(1)}
+R^2Z^{-5/4+o(1)}
+R^{-1/4+o(1)}Z^{d+o(1)}\\
&\le R^{-1/4+o(1)}
+R^{-1/12+o(1)}
+R^{-1/4+5d/3+o(1)}\\
&\le R^{d-1/12+o(1)},
\end{aligned}
\end{equation}
where we used
\[
-\frac14+\frac{5d}{3}
\le d-\frac1{12},
\qquad 0\le d\le\frac14.
\]
This contradicts the definition of $d$. Hence $\mathbf b=0$.

We now return to Proposition~\ref{prop:3.1}. Since $\omega\not\equiv0$, the integral $\int_{B_R}|\omega|^2\,dx$ is bounded below by a positive constant for all sufficiently large $R$. Thus, by Proposition~\ref{prop:3.1}, \eqref{eq:3.21}, and H\"older's inequality, we obtain
\begin{equation}\label{eq:3.31}
\begin{aligned}
\int_{B_R}|\omega|^2\,dx
&\le C\left(\int_{B_R}|\omega|^2\,dx\right)^2\\
&\le CR^{-3/2}g(R)^{1/2}
\left(R+\frac{1}{R}\int_{A_R}|u|\,dx\right)\\
&\le Cg(R)^{1/2}
\left(R^{-1/2}+\|u\|_{L^6(A_R)}\right).
\end{aligned}
\end{equation}
Since $g(R)=R^{o(1)}$, we have
\[
R^{-1/2}g(R)^{1/2}\longrightarrow0
\qquad\text{as }R\to+\infty.
\]
Absorbing this term into the left-hand side of \eqref{eq:3.31}, we obtain
\[
\int_{B_R}|\omega|^2\,dx
\le Cg(R)^{1/2}\|u\|_{L^6(A_R)}.
\]
Moreover, by \eqref{eq:3.23} and $g(R)=R^{o(1)}$,
\[
\int_{B_R}|\omega|^2\,dx=O(R^{1/3}).
\]
Since $\mathbf b=0$, these estimates and Lemma~\ref{lem:2.1} with growth exponent $1/3$ and $a=1/2$ give
\[
\begin{aligned}
\left(\int_{B_R}|\omega|^2\,dx\right)^2
&\le Cg(R)\|u\|_{L^6(A_R)}^2\\
&\le Cg(R)\int_{\mathbb R^3}
\left(\frac{R|y|}{(R+|y|)^2}\right)^{1/2}
|\omega(y)|^2\,dy.
\end{aligned}
\]
Applying Lemma~\ref{lem:2.2} with growth exponent $1/3$ and $a=1/2$, we conclude that $\omega\equiv0$, contradicting our initial assumption.

\medskip
\noindent\textbf{Case (ii): \eqref{eq:1.12}.}
By the vorticity decay assumption, we have
\begin{equation}\label{eq:3.32}
\int_{|x|>R}|\omega|^2\,dx
=o(R^{-1/5})
\qquad\text{as }R\to+\infty.
\end{equation}
In particular, $\omega\in L^2(\mathbb R^3)$. By Lemma~\ref{lem:2.1} with growth exponent $0$, there exists $\mathbf b\in\mathbb R^3$ such that $u=\mathbf b+v$, where $v$ is given by \eqref{eq:2.5}. Moreover, by \eqref{eq:2.7}, we have
$v\in L^6(\mathbb R^3)$. Using the div--curl identity and H\"older's inequality, we obtain
\[
\begin{aligned}
\int_{B_R}|\nabla u|^2\,dx
&\le \int_{\mathbb R^3}|\nabla(\phi_Rv)|^2\,dx\\
&\le C\int_{B_{2R}}|\omega|^2\,dx
+CR^{-2}\int_{A_R}|v|^2\,dx\\
&\le C\|\omega\|_{L^2(\mathbb R^3)}^2
+C\|v\|_{L^6(\mathbb R^3)}^2.
\end{aligned}
\]
Letting $R\to+\infty$, we obtain $\nabla u\in L^2(\mathbb R^3)$.

We next establish a decay estimate for $v$. By \eqref{eq:1.12}, for every $\varepsilon>0$, there exists $T>1$ such that
\[
|\omega(y)|\le\varepsilon|y|^{-8/5}
\qquad\text{for }|y|>T.
\]
Hence, by \eqref{eq:2.5}, for $|x|>2T$, we have
\[
\begin{aligned}
|v(x)|
&\le C\int_{B_T}
\frac{|\omega(y)|}{|x-y|^2}\,dy
+C\int_{|y|>T}
\frac{|\omega(y)|}{|x-y|^2}\,dy\\
&\le C_T|x|^{-2}
+C\varepsilon\int_{\mathbb R^3}
\frac{dy}{|y|^{8/5}|x-y|^2}\\
&\le C_T|x|^{-2}
+C\varepsilon|x|^{-3/5}.
\end{aligned}
\]
Here the last inequality follows from the change of variables $y=|x|z$, since
\[
\int_{\mathbb R^3}
\frac{dy}{|y|^{8/5}|x-y|^2}
=|x|^{-3/5}
\int_{\mathbb R^3}
\frac{dz}{|z|^{8/5}|x/|x|-z|^2}
=C|x|^{-3/5}.
\]
Since $\varepsilon>0$ is arbitrary, we obtain
\begin{equation}\label{eq:3.33}
|u(x)-\mathbf b|=|v(x)|
=o(|x|^{-3/5})
\qquad\text{as }|x|\to+\infty.
\end{equation}

We next show that $\mathbf b=0$. Suppose, to the contrary, that $\mathbf b\ne0$. In view of $\nabla u\in L^2(\mathbb R^3)$ and \eqref{eq:3.33}, the result of Galdi \cite[Theorems X.5.1 and X.7.2]{12} implies that $u\equiv\mathbf b$, contradicting our assumption that $\omega\not\equiv0$. Hence $\mathbf b=0$, and \eqref{eq:3.33} gives
\[
|u(x)|=o(|x|^{-3/5})
\qquad\text{as }|x|\to+\infty.
\]

Applying Proposition~\ref{prop:3.2} and using \eqref{eq:3.32}, we obtain
\begin{equation}\label{eq:3.34}
\begin{aligned}
\int_{|x|>2R}|\nabla Q|^2\,dx
&\le C\int_{|x|>R}
\left(|u|^2+|x|^{-2}\right)|\omega|^2\,dx\\
&\le C\left(
\sup_{|x|>R}|u(x)|^2+R^{-2}
\right)\int_{|x|>R}|\omega|^2\,dx\\
&=o(R^{-7/5}).
\end{aligned}
\end{equation}
Consequently,
\[
R\int_{|x|>R}|\nabla Q|^2\,dx
=o(R^{-2/5})\longrightarrow0
\qquad\text{as }R\to+\infty.
\]
Thus the assumption \eqref{eq:3.1} of Proposition~\ref{prop:3.1} is satisfied. Moreover, by the decay estimate for $u$, we have
\[
2R+\frac{1}{2R}\int_{A_{2R}}|u|\,dx
\le 2R+CR^2\sup_{|x|>R}|u(x)|
=o(R^{7/5}).
\]
Applying Proposition~\ref{prop:3.1} with radius $2R$ and using \eqref{eq:3.34}, we obtain
\begin{equation}\label{eq:3.35}
\begin{aligned}
\int_{B_R}|\omega|^2\,dx
&\le
\left(\int_{B_{2R}}|\omega|^2\,dx\right)\\
&\le C\left(
2R+\frac{1}{2R}\int_{A_{2R}}|u|\,dx
\right)^{1/2}
\left(\int_{|x|>2R}|\nabla Q|^2\,dx\right)^{1/2}\\
&=o(1).
\end{aligned}
\end{equation}
Letting $R\to+\infty$, we obtain $\omega\equiv0$, a contradiction.

Thus, in either case, we have $\omega\equiv0$. Since $\nabla\cdot u=0$, it follows that $\Delta u=0$. By the standard interior estimate for harmonic functions and \eqref{eq:1.10}, for every fixed $x\in\mathbb R^3$ and all sufficiently large $R$, we have
\[
|\nabla u(x)|
\le CR^{-5/2}\|u\|_{L^2(B_{2R})}
=o(1).
\]
Letting $R\to+\infty$, we conclude that $u$ is a constant vector. Substituting this into \eqref{eq:1.1}, we obtain that $p$ is constant.
\end{proof}

\section*{Declarations}

\subsection*{Funding}

Juhyeong Lee was partially supported by the Natural Sciences and Engineering Research Council of Canada (NSERC) under Grant No.~RGPIN-2023-04534. Zhibing Zhang was partially supported by the Anhui Provincial Natural Science Foundation under Grant No.~2608085MA006.

\subsection*{Competing Interests}

The authors declare that they have no competing interests.

\bigskip

\noindent\textbf{Juhyeong Lee.}
Department of Mathematics, University of British Columbia,
Vancouver, BC V6T 1Z2, Canada;
email: \texttt{jhlee@math.ubc.ca}

\medskip
\noindent\textbf{Zhibing Zhang.}
School of Mathematics and Statistics, Anqing Normal University,
Anqing 246133, China;
email: \texttt{zhibingzhang29@126.com}

\end{document}